\documentclass[11pt,a4paper]{article}
\usepackage[T1]{fontenc}
\usepackage{lmodern,microtype}
\usepackage[hmargin=26mm,top=24mm,bottom=25mm,footskip=12mm]{geometry}
\usepackage{amsmath,amssymb,amsthm,needspace}
\usepackage{booktabs,tabularx,caption}
\usepackage[hidelinks]{hyperref}
\hypersetup{
  pdftitle={An asymptotically tight upper bound for Property O},
  pdfauthor={Zhijun Xu},
  pdfsubject={The minimum number of edges in oriented uniform hypergraphs with Property O},
  pdfkeywords={Property O, oriented hypergraphs, permutation coverings}}

\newtheorem{theorem}{Theorem}[section]
\newtheorem{lemma}[theorem]{Lemma}
\newtheorem{proposition}[theorem]{Proposition}
\newtheorem{claim}{Claim}
\newcommand{\E}{\mathbb E}
\newcommand{\Prob}{\mathbb P}
\newcommand{\G}{\mathcal G}
\makeatletter
\renewcommand{\@maketitle}{%
  \begin{center}
    {\large\bfseries\@title\par}
    \vspace{.7\baselineskip}
    {\normalsize\scshape\begin{tabular}[t]{c}\@author\end{tabular}\par}
  \end{center}\vspace{.4\baselineskip}}
\makeatother

\title{An asymptotically tight upper bound for Property~O}
\author{Zhijun Xu\thanks{School of Mathematical Sciences and LPMC,
Nankai University, Tianjin 300071, China.\newline
\mbox{Email: \href{mailto:zhj_xu@mail.nankai.edu.cn}{\nolinkurl{zhj_xu@mail.nankai.edu.cn}}.}}}
\date{}

\begin{document}
\setlength{\abovedisplayskip}{8pt plus 2pt minus 3pt}
\setlength{\belowdisplayskip}{8pt plus 2pt minus 3pt}
\maketitle

\begin{abstract}
\noindent
An oriented \(k\)-uniform hypergraph has Property~O if every linear
order of its vertices contains at least one oriented edge as a
subsequence. Let \(f(k)\) be the minimum number of edges in such a
hypergraph. Duffus, Kay and R\"odl asked whether \(f(k)/k!\) tends to
infinity. We prove that \(f(k)\le 2000\,k!\) for all sufficiently large
\(k\). Together with the classical lower bound \(f(k)\ge k!\), this
gives \(f(k)=\Theta(k!)\).

\smallskip\noindent\textbf{Key words.}\enspace
Property~O, oriented hypergraphs, permutation coverings
\end{abstract}

\section{Introduction}

Throughout, \(k\ge2\) is an integer and all logarithms are natural.
For a finite set \(X\), let \(\binom Xr\) denote the family of its
\(r\)-element subsets.
An \emph{oriented \(k\)-uniform hypergraph} \(H=(V,\mathcal E)\)
consists of a finite set \(V\) and a family \(\mathcal E\) of ordered
\(k\)-tuples of distinct vertices of \(V\), no two with the same
underlying set. An edge \((v_1,\ldots,v_k)\) is \emph{consistent}
with a linear order \(<\) on \(V\) if \(v_1<\cdots<v_k\).
We say that \(H\) has the \emph{ordering property}, or
\emph{Property~O}, if every linear order on \(V\) is consistent
with some edge of \(H\).

Let \(f(k)\) be the minimum number of edges in an oriented
\(k\)-uniform hypergraph with Property~O. Motivated by Property~B
and ordered Ramsey theory, Duffus, Kay and R\"odl~\cite[Theorem~1.1]{DKR}
introduced Property~O and proved that
\[
                 k!\le f(k)\le k^2(\log k)k!
\]
for all sufficiently large \(k\). The lower bound holds for every \(k\).
Each edge is consistent with a uniformly random order of \(V\) with
probability \(1/k!\). If \(H\) has Property~O, the expected number
of consistent edges is therefore \(|\mathcal E|/k!\ge1\).

Kronenberg, Kusch, Lamaison, Micek and Tran~\cite[Theorem~1.3]{KKLMT}
improved both bounds. For \(k\ge3\) they proved that
\[
 k!+1\le f(k)\le
 \bigl(\lfloor k/2\rfloor+1\bigr)k!-\lfloor k/2\rfloor(k-1)! .
\]
Duffus, Kay and R\"odl~\cite[Problem~1]{DKR} asked whether
\(f(k)/k!\to\infty\) as \(k\to\infty\). This problem was
raised again in~\cite[Problem~4.1]{KKLMT}, \cite[Question~5.1]{JLO}
and~\cite[Problem~17]{Barbosa}. We answer this question in the negative.

\begin{theorem}\label{thm:main}
For all sufficiently large \(k\), we have \(f(k)\le 2000\,k!\).
\end{theorem}

\noindent
Thus \(f(k)=\Theta(k!)\).

For comparison, let \(n(k)\) be the minimum number of vertices in an
oriented \(k\)-uniform hypergraph with Property~O. The construction
in~\cite[Section~2]{DKR} orders each \(k\)-subset of \(V\) independently and
uniformly at random, giving \(n(k)\le(1+o(1))(k/e)^2\). Conversely,
\(k!\le\binom{n(k)}k\le n(k)^k/k!\), so Stirling's formula gives
\(n(k)\ge(k!)^{2/k}\sim(k/e)^2\). Hence
\(n(k)\sim(k/e)^2\)~\cite[Section~4]{KKLMT}.

Barbosa~\cite[Theorem~3]{Barbosa} proved that, for \(k\ge3\), every
oriented \(k\)-uniform hypergraph on \(V\) that is minimal with
Property~O under vertex and edge deletion has at least \(|V|+2\)
edges. For linear hypergraphs, in which any two edges meet in at
most one vertex, Jiang, Lamaison and Ouyang~\cite{JLO} determined
the minimum number of edges for Property~O up to a polynomial factor
in \(k\). They also studied variants inspired by the
Erd\H{o}s--Szekeres theorem~\cite{ES} in which a single vertex order
prescribes all edge orders up to reversal.

\Needspace{5\baselineskip}
We now outline the proof of Theorem~\ref{thm:main}.
Kronenberg et al.~\cite{KKLMT} treat each permutation of a fixed
\((k-1)\)-set separately. They append a new vertex to the permutation
and use a replacement argument to cover the other possible positions
of this vertex. We recall their construction in Section~\ref{subsec:replace}.

Our aim is to use the same edge for many permutations.
To see how this can be done, start with a permutation of \(k+1+r\)
vertices and distinguish \(r+2\) entries, where \(r\ge1\).
Deleting \(r\) of these entries in all possible ways gives
\(\binom{r+2}{2}\) permutations of length \(k+1\). They all contain
the \((k-1)\)-tuple obtained by deleting all \(r+2\) distinguished
entries. Insert a new vertex immediately after a fixed entry of this
tuple to form an edge. In each of the \(\binom{r+2}{2}\) permutations,
placing the new vertex immediately after the same entry gives an
order consistent with this edge.
The difficulty is to cover all insertion positions with at most
one orientation of each underlying \(k\)-set.

We use an idea from the work of Cooper, Ellis and
Kahng~\cite[proof of Proposition~7]{CEK} and Krivelevich, Sudakov and
Vu~\cite[Section~III]{KSV} on covering codes. A partial cover on one block of
coordinates leaves a smaller family to be covered on the next block.
In Section~\ref{sec:orders} we use disjoint blocks of vertices to
reduce Theorem~\ref{thm:main} to Lemma~\ref{lem:local} on
interleavings. In Section~\ref{sec:insert} we prove the lemma using
disjoint blocks of indices to cover insertion positions. In both
arguments, Lemma~\ref{lem:replace} covers the remaining permutations
individually.

\section{Covering permutations}\label{sec:orders}

We identify a linear order \(x_1<\cdots<x_n\) of \(X\) with the
permutation \(x_1\cdots x_n\). For \(Y\subseteq X\), let \(\sigma|_Y\)
denote the order induced on \(Y\) by an order \(\sigma\) of \(X\).
We say that \(\sigma\) \emph{contains} an order \(\pi\) of \(Y\)
if \(\sigma|_Y=\pi\).

For a permutation \(\rho=x_1\cdots x_n\) and \(U\subseteq\{1,\ldots,n\}\),
write \(\rho-U\) for the subsequence obtained by deleting \(x_i\)
for all \(i\in U\).

\subsection{Deleting entries in odd positions}

On each block of vertices we shall sample permutations \(\rho\)
so that most orders of the block contain a selected subsequence
\(\rho-U\). To estimate how many samples suffice, we first consider
one random \(\rho\). Since several choices of \(U\) may work for the
same order, we count only the cases in which the choice is unique.
Deleting only entries in odd positions ensures that the neighbors
of each deleted entry are retained.

\begin{lemma}\label{lem:odd}
Let \(|X|=n=2\ell\) and \(I=\{1,3,\ldots,n-1\}\). For an integer
\(1\le r\le\ell\), let \(b=n-r\). Fix a family \(\G\subseteq\binom Ir\)
and a permutation \(\sigma\) of \(X\). If \(\rho\) is chosen uniformly
at random from all permutations of \(X\), then
\[
 \Prob\bigl(\sigma\text{ contains }\rho-U\text{ for some }U\in\G\bigr)
 \ge \frac{|\G|}{b!}\,e^{-r/b}.
\]
\end{lemma}

\begin{proof}
Let \(R\) and \(S\) be independent uniform permutations of \(X\), and
let \(E\) be the event that \(S\) contains \(R-U\) for some \(U\in\G\).
The probability in the lemma is \(\Prob(E\mid S=\sigma)\).
For any two permutations \(\pi,\pi'\) of \(X\), relabel the \(i\)th
entry of \(\pi\) by the \(i\)th entry of \(\pi'\) for each \(i\).
Applying this relabeling to both \(R\) and \(S\) preserves their joint
distribution and the event \(E\), since \(U\) specifies positions.
Hence
\[
 \Prob(E\mid S=\pi)=\Prob(E\mid S=\pi'),\qquad
 \Prob(E\mid R=\pi)=\Prob(E\mid R=\pi').
\]
Averaging over all \(\pi'\) in each equality gives, for any fixed
permutation \(\rho=x_1\cdots x_n\),
\[
 \Prob(E\mid S=\sigma)=\Prob(E)=\Prob(E\mid R=\rho).
\]
Thus we may fix \(\rho\) and choose \(\sigma\) uniformly at random.

Let \(T_1,\ldots,T_n\) be independent uniform random variables on
\((0,1)\). Ordering the \(x_i\) by increasing \(T_i\) gives a uniform
permutation \(\sigma\) by symmetry. Fix \(U\in\G\) and let
\(j_1<\cdots<j_b\) be the retained indices. For the event \(E_U\)
that \(\sigma\) contains \(\rho-U\), we have
\[
 E_U=\{T_{j_1}<\cdots<T_{j_b}\},\qquad \Prob(E_U)=\frac1{b!}.
\]
Conditional on \(E_U\), the variables \(T_i\) for \(i\in U\) remain
independent and uniform on \((0,1)\), as \(E_U\) depends only on the
retained variables.

Let \(T_0=0\). For \(i\in U\), let
\[
             J_i=(T_{i-1},T_{i+1}),\qquad W_i=T_{i+1}-T_{i-1}.
\]
For \(i>1\), the even indices \(i-1\) and \(i+1\) are both retained,
and their vertices are consecutive in \(\rho-U\). For \(i=1\), the
first retained vertex is \(x_2\). Thus \(J_i\) is the interval in
which \(T_i\) must lie to restore \(x_i\) to its original position
relative to the retained vertices.

If \(E_{U'}\) also occurs for some \(U'\in\G\) distinct from \(U\),
choose \(i\in U\setminus U'\), which exists since \(|U|=|U'|\).
The subsequence \(\rho-U'\) retains \(x_i\) and every even-indexed
vertex, so \(T_i\in J_i\). Thus, on \(E_U\), the choice \(U\)
is unique if \(T_i\notin J_i\) for every \(i\in U\).

Given the retained values on \(E_U\), the probability that
\(T_i\notin J_i\) for every \(i\in U\) is \(\prod_{i\in U}(1-W_i)\).
Since the \(W_i\) need not be independent, we first compute the
expected logarithm of each factor and then apply Jensen's inequality.

Conditional on \(E_U\), the vector \((T_{j_1},\ldots,T_{j_b})\)
is uniform on the simplex \(0<t_1<\cdots<t_b<1\). For \(i\in U\),
choose \(a\) with \(j_a=i+1\). Then \(W_i=t_a-t_{a-1}\), where
\(t_0=0\). For \(0\le y<1\), subtracting \(y\) from
\(t_a,\ldots,t_b\) translates the region \(t_a-t_{a-1}>y\) onto
the simplex \(0<t_1<\cdots<t_b<1-y\). Comparing volumes gives
\[
 \Prob(W_i>y\mid E_U)=\frac{(1-y)^b/b!}{1/b!}=(1-y)^b.
\]
Thus \(1-W_i\) has conditional density \(bu^{b-1}\) on \((0,1)\).
Integration by parts yields
\[
 \E[\log(1-W_i)\mid E_U]=b\int_0^1u^{b-1}\log u\,du=-\frac1b.
\]
Averaging over the retained values and applying Jensen's inequality
to the exponential function gives
\[
 \begin{aligned}
 \Prob(T_i\notin J_i\text{ for all }i\in U\mid E_U)
 &=\E\left[\prod_{i\in U}(1-W_i)\,\middle|\,E_U\right]\\
 &\ge\exp\left(\sum_{i\in U}\E[\log(1-W_i)\mid E_U]\right)=e^{-r/b}.
 \end{aligned}
\]
Multiplying by \(\Prob(E_U)=1/b!\) gives
\[
 \Prob\left(E_U\setminus\bigcup_{U'\in\G\setminus\{U\}}E_{U'}\right)
 \ge \frac{e^{-r/b}}{b!}.
\]
The events on the left are disjoint as \(U\) varies, so summing over
\(U\in\G\) proves the lemma.
\end{proof}

\subsection{Covering a prescribed order}\label{subsec:replace}

A family of oriented edges on \(V\) \emph{covers} a permutation
\(\pi\) of \(X\subseteq V\) if every order on \(V\) containing
\(\pi\) is consistent with some edge of the family. To cover orders
missed by the random construction, we use the following replacement
step of Kronenberg et al.

\begin{lemma}[{\cite[proof of Theorem~1.3, step~(2)]{KKLMT}}]\label{lem:replace}
Let \(v_1\cdots v_k\) be a permutation of \(k\) vertices and let
\(z\) be a new vertex. There are \(\lfloor k/2\rfloor+1\) oriented
edges on \(\{v_1,\ldots,v_k,z\}\) that cover \(v_1\cdots v_k\).
Each edge contains \(z\), and their underlying \(k\)-sets are distinct.
\end{lemma}

\begin{proof}
Let \(L=\{i:1\le i<k,\ i\text{ odd}\}\cup\{k\}\).
For each \(i\in L\), take the edge
\[
        (v_1,\ldots,v_{i-1},z,v_{i+1},\ldots,v_k).
\]
There are \(|L|=\lfloor k/2\rfloor+1\) edges, distinguished by the
omitted vertex \(v_i\). Fix a linear order \(<\) on
\(\{v_1,\ldots,v_k,z\}\) with \(v_1<\cdots<v_k\). Let \(h\) be the
number of vertices \(v_j\) preceding \(z\). The edge indexed by
\(i\) is consistent with \(<\) whenever \(h=i-1\) or \(h=i\), since
in either case deleting \(v_i\) leaves exactly \(v_1,\ldots,v_{i-1}\)
before \(z\). Since \(\bigcup_{i\in L}\{i-1,i\}=\{0,\ldots,k\}\),
one of the edges is consistent with \(<\).
\end{proof}

To recover the upper bound in~\cite{KKLMT}, fix a \((k-1)\)-set
\(X\). For each permutation \(\pi=u_1\cdots u_{k-1}\) of \(X\),
add a new vertex \(a_\pi\) and the edge \((u_1,\ldots,u_{k-1},a_\pi)\).
For each of the \(k-1\) ways to insert \(a_\pi\) before an entry of
\(\pi\), apply Lemma~\ref{lem:replace} to the resulting order with
a fresh vertex \(z\). In any linear order inducing \(\pi\) on \(X\),
the initial edge is consistent if \(a_\pi\) follows \(u_{k-1}\).
Otherwise the lemma applies at the position of \(a_\pi\).
The \(a_\pi\) distinguish the initial edges, and the fresh vertices
\(z\) distinguish different applications of the lemma. The edge count is
\[
 (k-1)!+(k-1)!(k-1)\bigl(\lfloor k/2\rfloor+1\bigr)
 =\bigl(\lfloor k/2\rfloor+1\bigr)k!-\lfloor k/2\rfloor(k-1)! .
\]

\subsection{Interleavings}

Applying Lemma~\ref{lem:replace} to the first \(k\) entries of a
permutation of \(k+1\) vertices covers that permutation at a cost of
\(\Theta(k)\) edges. We reserve this construction for the exceptions
and cover the other permutations in groups.

An \emph{interleaving} of two permutations of disjoint sets is an
order of their union containing both permutations as subsequences.
When an order on a block contains \(\rho-U\), we must allow every
interleaving of \(\rho-U\) with the order of the vertices outside
the block.

We write \(n=m^{1-o(1)}\) when \(n\le m\) and
\(\log n/\log m\to1\) as \(m\to\infty\).

\begin{lemma}\label{lem:local}
Let \(m=k+1\) and \(n=2\ell\le m\) with \(n=m^{1-o(1)}\).
Let \(I=\{1,3,\ldots,n-1\}\) and \(r=\ell-\lfloor n^{3/4}\rfloor\).
For all sufficiently large \(m\), there is a family
\(\G\subseteq\binom Ir\) of size \((1-o(1))\binom{\ell}{r}\)
with the following property.

Let \(b=n-r\) and \(d=m-b\). For any permutations
\(\rho=x_1\cdots x_n\) and \(\tau=y_1\cdots y_d\) of disjoint sets,
there is an oriented \(k\)-uniform hypergraph that covers every
interleaving of \(\rho-U\) and \(\tau\) for every \(U\in\G\).
The number of edges is at most
\[
              19\,\frac{mN}{r^2},\qquad
              \text{where}\qquad N=\binom{\ell}{r}\binom mb .
\]
Each edge contains exactly one vertex outside
\(\{x_1,\ldots,x_n\}\cup\{y_1,\ldots,y_d\}\).
\end{lemma}

We defer the proof of Lemma~\ref{lem:local} to Section~\ref{sec:insert}.
Since \(\G\) depends only on \(m\) and \(n\), we may fix it before
sampling \(\rho\) in Lemma~\ref{lem:odd}. For each \(U\in\G\),
choosing the \(b\) positions of \(\rho-U\) determines the interleaving,
and distinct \(U\) omit different vertices. Thus Lemma~\ref{lem:local}
covers \(|\G|\binom mb=(1-o(1))N\) orders. For \(n=\Theta(m)\) it
uses \(O(N/m)\) edges, whereas applying Lemma~\ref{lem:replace}
to each order separately would use \(\Theta(mN)\).

\subsection{Covering permutations in stages}\label{subsec:main}

We sample permutations \(\rho\) on disjoint blocks of vertices,
one block at a time. Lemma~\ref{lem:odd} bounds the proportion of
orders on each block that contain none of the selected subsequences
\(\rho-U\). For each \(\rho\), Lemma~\ref{lem:local} gives a hypergraph
covering all interleavings of these subsequences with a prescribed
order \(\tau\) outside the block. We use Lemma~\ref{lem:replace} to
cover individually the few permutations missed on every block.
The advantage of proceeding in stages is that \(\tau\) determines
the order on every earlier block. By considering only those \(\tau\)
missed on all earlier blocks, we reduce the number of applications
of Lemma~\ref{lem:local} in proportion to the number of permutations
left to cover.

\begin{proof}[Proof of Theorem~\ref{thm:main}]
Let \(X\) have \(m=k+1\) vertices. For integers \(s\ge0\), let
\[
       a_s=\frac{5}{6^{s+1}},\qquad c_s=3\log 6+\frac{2^s}{20}.
\]
The constant term in \(c_s\) keeps the total cost of the successive
stages small, while the exponential term ensures that sufficiently
few permutations remain uncovered after the last stage.
Block \(s\) will have about \(a_sm\) vertices, and at most a fraction
\(e^{-c_s}\le6^{-3}\) of its orders will miss all the selected
subsequences. The number \(r\) of deleted entries is asymptotic to
half the block size.

\Needspace{8\baselineskip}
From one block to the next, \(1/r^2\) in
Lemma~\ref{lem:local} therefore increases by a factor of about \(36\),
while the proportion of orders left to cover decreases by a factor
of at least \(6^3\). Summing two geometric series gives
\begin{equation}\label{eq:sum}
 \begin{aligned}
 \sum_{s\ge0}\frac{2c_s}{6^{3s}a_s^2}
 &=2\left(\frac65\right)^2
   \sum_{s\ge0}\left(\frac{3\log 6}{6^s}+\frac{1}{20\cdot3^s}\right)\\
 &=2\left(\frac65\right)^2
   \left(\frac{18}5\log 6+\frac{3}{40}\right)<19 .
 \end{aligned}
\end{equation}

Let \(J=\lceil\sqrt{\log m}\rceil\). We need \(J=o(\log m)\) to
keep all blocks large enough for Lemma~\ref{lem:local} and
\(2^J/\log m\to\infty\) to bound the cost of the final exceptions.
Since \(\sum_{j\ge0}a_j=1\),
we may choose pairwise disjoint subsets \(X_0,\ldots,X_{J-1}\)
of \(X\) with \(n_j=|X_j|=2\lfloor a_jm/2\rfloor\).

At step \(j\), let \(n=n_j\) and take \(\G\) and the parameters
\(\ell,I,r,b,d,N\) from Lemma~\ref{lem:local}.
Since \(J=o(\log m)\), we have
\(\min_{j<J}a_jm=5m/6^J=m^{1-o(1)}\).
Thus \(n_j\sim a_jm\), \(n_j=m^{1-o(1)}\) and
\(r\sim b\sim a_jm/2\) uniformly in \(j\).
The estimate \(|\G|=(1-o(1))\binom{\ell}{r}\) is also uniform,
since the lemma applies along every sequence \(j=j(m)<J\).

Choose \(L_j\) permutations \(\rho\) of \(X_j\) independently
and uniformly at random, where
\[
      L_j=\left\lceil c_j e^{r/b}\frac{b!}{|\G|}\right\rceil
          =(e+o(1))c_j\frac{b!}{\binom{\ell}{r}} .
\]
Indeed, \(r/b\to1\) and \(b!/\binom{\ell}{r}\ge\ell!/2^\ell\to\infty\),
so rounding has a negligible effect. For each sampled \(\rho\),
select the subsequences \(\rho-U\) with \(U\in\G\).
Let \(\mathcal B_j\) consist of the orders of \(X_j\) containing
none of the selected subsequences. By Lemma~\ref{lem:odd} and
independence, each fixed order \(\sigma\) of \(X_j\) satisfies
\[
 \Prob(\sigma\in\mathcal B_j)
 \le\left(1-\frac{|\G|e^{-r/b}}{b!}\right)^{L_j}
 \le\exp\left(-L_j\,\frac{|\G|e^{-r/b}}{b!}\right)\le e^{-c_j}.
\]
Summing over \(\sigma\) gives \(\E|\mathcal B_j|\le n_j!e^{-c_j}\).
For each \(j\), fix a choice with \(|\mathcal B_j|\le n_j!e^{-c_j}\).

A selected subsequence \(\rho-U\) and the vertices of
\(X\setminus X_j\) account for only \(b+(m-n)=m-r\) vertices.
To obtain orders of length \(m\), add a set \(Y_j\) of \(r\) new
vertices shared by all applications at step \(j\). Let
\[
            Z_j=(X\setminus X_j)\cup Y_j,\qquad |Z_j|=m-b=d .
\]
For each chosen \(\rho\) on \(X_j\), apply Lemma~\ref{lem:local} to
\(\rho\) and every order \(\tau\) on \(Z_j\) satisfying
\[
                 \tau|_{X_i}\in\mathcal B_i\qquad(0\le i<j).
\]
A uniform order of \(Z_j\) induces independent uniform orders on
the disjoint subsets \(X_i\), \(i<j\), as seen by assigning independent
uniform numbers to the vertices as in Lemma~\ref{lem:odd}.
Thus the number of choices for \(\tau\) is
\[
 d!\prod_{i<j}\frac{|\mathcal B_i|}{n_i!}
 \le d!\prod_{i<j}e^{-c_i}\le d!\,6^{-3j}.
\]
Use fresh vertices outside \(X\cup\bigcup_i Y_i\) for each application
of Lemma~\ref{lem:local}. Each edge contains exactly one such vertex,
so edges from different applications have distinct underlying \(k\)-sets.

Consider an order \(\sigma\) of all the vertices. Suppose \(j\) is the
first index for which \(\sigma|_{X_j}\notin\mathcal B_j\). Then
\(\sigma|_{X_j}\) contains \(\rho-U\) for a chosen \(\rho\) and some
\(U\in\G\). By the minimality of \(j\), \(\tau=\sigma|_{Z_j}\)
satisfies all the restrictions above. Restricting \(\sigma\) to the
\(b\) vertices of \(\rho-U\) and the \(d\) vertices of \(\tau\) gives
an interleaving covered at step \(j\). Thus an edge chosen at this
step is consistent with \(\sigma\).

It remains to cover the permutations of \(X\) missed on every block.
By independence of the orders induced on disjoint blocks, their number is
\[
       m!\prod_{j<J}\frac{|\mathcal B_j|}{n_j!}
       \le m!\exp\left(-\sum_{j<J}c_j\right)
       \le m!\exp\left(-\frac{2^J-1}{20}\right).
\]
For each such permutation \(\pi=v_1\cdots v_{k+1}\), apply
Lemma~\ref{lem:replace} to \(v_1\cdots v_k\) with a fresh vertex
\(z_\pi\). These edges cover \(\pi\), and \(z_\pi\) distinguishes
their underlying sets from those used elsewhere. Since \(m!=m\,k!\)
and \(2^J/\log m\to\infty\), the number of edges added here,
divided by \(k!\), is at most
\[
 \bigl(\lfloor k/2\rfloor+1\bigr)m
          \exp\left(-\frac{2^J-1}{20}\right)=o(1).
\]

\Needspace{9\baselineskip}
We now count the edges used on the blocks. At step \(j\), each of the
\(L_j\) sampled permutations \(\rho\) gives at most \(d!\,6^{-3j}\) choices of \(\tau\).
By Lemma~\ref{lem:local}, the number of edges at step \(j\),
divided by \(k!\), is at most
\[
 \begin{aligned}
 \frac{L_jd!}{6^{3j}k!}\,\frac{19mN}{r^2}
 &=(19e+o(1))\frac{c_j}{6^{3j}}\left(\frac mr\right)^2\\
 &=(38e+o(1))\frac{2c_j}{6^{3j}a_j^2},
 \end{aligned}
\]
where we used \(N=\binom{\ell}{r}\binom mb\), \(b!d!\binom mb=m!=m\,k!\)
and \(r\sim a_jm/2\).
The error term is uniform in \(j\). Summing over \(j<J\), adding
the \(o(k!)\) edges for the exceptional orders and applying~\eqref{eq:sum},
we obtain
\[
 \frac{f(k)}{k!}
 \le (38e+o(1))\sum_{j\ge0}\frac{2c_j}{6^{3j}a_j^2}+o(1)
 \le 2e\cdot19^2+o(1)<2000
\]
for all sufficiently large \(k\).
\end{proof}

\section{Proof of Lemma~\ref{lem:local}}\label{sec:insert}

Fix \(\rho=x_1\cdots x_n\) and \(\tau=y_1\cdots y_d\) as in
Lemma~\ref{lem:local}. For \(U\in\binom Ir\), restore each deleted
\(x_i\) immediately before \(x_{i+1}\) in an interleaving of \(\rho-U\)
and \(\tau\) to obtain an interleaving \(w\) of \(\rho\) and \(\tau\).
Let \(A=A(w)\) consist of the odd indices \(i\) for which \(x_i\)
immediately precedes \(x_{i+1}\) in \(w\), so \(U\subseteq A\).
For \(R\subseteq I\), write \(w_R\) for \(w\) with the entries
\(x_i\), \(i\in R\), deleted. Thus \(w_U\) is the original interleaving.
We encode a gap for a new vertex \(z_w\) in \(w_U\) by
\((w,U,\alpha)\), where the \emph{label} \(\alpha\) is the entry to
its left, or \(*\) for the initial gap. Let \(L(\pi)\) denote the
gap labels of a permutation \(\pi\). Deleting two more entries
indexed by \(T\in\binom{A\setminus U}2\) gives \(w_D\), where
\(D=U\cup T\). For each \(D\) we may choose at most one label
\(\alpha_w(D)\) of \(w_D\). Inserting \(z_w\) there gives an edge
covering the gap with that label in every \(w_U\) with \(U\in\binom Dr\).

Let \(P_w\) consist of the \emph{common labels}, those that survive
deletion of all entries indexed by \(A\). We cover them in stages
as in the proof of Theorem~\ref{thm:main}. We mark subsets of disjoint
blocks \(B_s\subseteq I\) at random and retain \(U\) in \(\G\) if
every \(U\cap B_s\) is unmarked.
For \(R\subseteq A\), let \(F_s(R)\) denote the common labels remaining
before stage \(s\), with \(F_0(R)=P_w\). For \(U\in\G\) and
\(T\subseteq B_s\), \(D\) and \(U\) agree on all earlier blocks,
so \(F_s(D)=F_s(U)\). If \(Q=D\cap B_s\) is marked, we choose
\(\alpha_w(D)=f_s(Q,F_s(D))\), the first remaining label, if any,
in a random order of \(P_w\) assigned to \(Q\).
Removing all labels so chosen from \(F_s(U)\) gives \(F_{s+1}(U)\).
If \(D\) has no marked intersection, we sample separately from the
other labels \(\{x_i:i\in A\setminus D\}\) when available.
For \(U\in\G\), we cover \(w_U\) individually if any label is still missing.

To keep track of the indices used in assigning labels and updating
the sets \(F_s(R)\), we collect the notation in Table~\ref{tab:notation}.
We suppress \(w\) in \(\mathcal T_s(R)\), \(f_s(Q,F)\) and \(F_s(R)\).

\par\medskip
\noindent\begin{minipage}{\linewidth}
\captionsetup{hypcap=false,font=small,labelfont=bf,labelsep=period,position=top}
\captionof{table}{Notation for label assignments and updates at each stage.}
\label{tab:notation}
\small
\renewcommand{\arraystretch}{1.12}
\begin{tabularx}{\linewidth}{@{}>{$}l<{$}@{\hspace{1.6em}}>{\raggedright\arraybackslash}X@{}}
\toprule
B_s & The indices in \(I\) assigned to block \(s\), \(0\le s\le S=\lfloor\log(m+1)/(3\log 6)\rfloor\).\\
Z_i & For \(i\in I\setminus U\), the indicator that an entry of \(\tau\) lies between
\(x_i\) and \(x_{i+1}\) in \(w_U\).\\
h_s & \(|(A\setminus U)\cap B_s|\) for \(U\in\binom Ar\).\\
\mathcal T_s(R) & \(\binom{(A\setminus R)\cap B_s}{2}\), the pairs available for \(R\subseteq A\) at step \(s\).\\
P_w & \(L(w_A)\), the common labels.\\
f_s(Q,F) & For marked \(Q\subseteq B_s\) and nonempty \(F\subseteq P_w\), the first
element of \(F\) in the random order for \((w,s,Q)\). Otherwise the value is \(\bot\) (no choice).\\
F_s(R) & The common labels left for \(R\subseteq A\) before stage \(s\),
with \(F_0(R)=P_w\).\\
\xi_w(D) & For \(D\in\binom A{r+2}\), the random choice from
\(\{x_i:i\in A\setminus D\}\cup\{\bot\}\) used when no \(D\cap B_s\) is marked.\\
\alpha_w(D) & The label in \(L(w_D)\) chosen for \(D\in\binom A{r+2}\), or \(\bot\)
if no edge is chosen.\\
\mathcal M_w(U) & \(L(w_U)\setminus\{\alpha_w(U\cup T):T\in\binom{A\setminus U}2\}\),
the missing labels for \(U\in\binom Ar\).\\
\bottomrule
\end{tabularx}
\end{minipage}
\par\bigskip

We begin with the correspondence between interleavings and pairs
\((w,U)\). Recall that \(I=\{1,3,\ldots,n-1\}\) and \(n=2\ell\).
For instance, if \(w\) begins with \(y_1x_1x_2y_2x_3x_4\), then
\(w_{\{1,3\}}\) begins with \(y_1x_2y_2x_4\).
Different interleavings \(w\) may give the same \(w_U\).
The condition \(U\subseteq A(w)\) allows us to recover \(w\)
uniquely from \(w_U\) and \(U\).

\Needspace{10\baselineskip}
\pdfbookmark[2]{Lemma 3.1}{bmrestore}
\begin{lemma}\label{lem:restore}
For fixed \(U\subseteq I\), the map \(w\mapsto w_U\) is a bijection
from the interleavings \(w\) of \(\rho\) and \(\tau\) with
\(U\subseteq A(w)\) to the interleavings of \(\rho-U\) and \(\tau\).
In particular,
\begin{equation}\label{eq:pairs}
 \sum_w\binom{|A(w)|}{u}
 =\binom{\ell}{u}\binom{n+d-u}{n-u}
 \qquad(0\le u\le\ell).
\end{equation}
\end{lemma}

\begin{proof}
The inverse inserts \(x_i\) immediately before \(x_{i+1}\) for every
\(i\in U\). These insertions are well defined since the indices
\(i+1\) are distinct and even. For each \(U\in\binom Iu\) there are
\(\binom{n+d-u}{n-u}\) interleavings of \(\rho-U\) and \(\tau\).
Counting the pairs \((w,U)\) with \(U\in\binom{A(w)}u\) first by
\(w\) and then by \(U\) gives~\eqref{eq:pairs}.
\end{proof}

Fix \(w\) and recall that \(A=A(w)\) and
\(r=\ell-\lfloor n^{3/4}\rfloor\). For \(U\in\binom Ar\), the order
\(w_U\) has length \(m=n+d-r=k+1\), where \(b=n-r\) and \(d=m-b\).
To form a \(k\)-edge with one new vertex, we delete
two more entries from \(w_U\). For \(T=\{i,j\}\in\binom{A\setminus U}2\),
deleting \(x_i\) and \(x_j\) leaves \(w_D\), where \(D=U\cup T\).

For fixed \(D\in\binom A{r+2}\), all \(\binom{r+2}2\) orders \(w_U\)
with \(U\in\binom Dr\) contain \(w_D\). Inserting the same new vertex
immediately after a fixed entry of \(w_D\) in each \(w_U\) gives
orders containing a common \(k\)-edge. Since the position of this
entry may vary with \(U\), we identify a gap by its left neighbor.

For \(\pi=v_1\cdots v_a\), let \(V(\pi)=\{v_1,\ldots,v_a\}\) and
\(v_0=*\). Then \(L(\pi)=V(\pi)\cup\{*\}\), with \(v_j\) denoting the
gap after the first \(j\) entries. For a new vertex \(z\), write
\[
 \pi[v_j,z]=v_1\cdots v_j\,z\,v_{j+1}\cdots v_a
 \qquad(0\le j\le a).
\]

\Needspace{8\baselineskip}
\pdfbookmark[2]{Proposition 3.2}{bmlabels}
\begin{proposition}\label{prop:labels}
For each \(w\) let \(z_w\) be a distinct new vertex. For each
\(D\in\binom{A(w)}{r+2}\) choose
\(\alpha_w(D)\in L(w_D)\cup\{\bot\}\), where
\(\bot\notin L(w_D)\) denotes no choice. If \(\alpha=\alpha_w(D)\ne\bot\),
include the edge \(w_D[\alpha,z_w]\). These edges have distinct
underlying \(k\)-sets. Restriction to the vertex set
\(V(w_D)\cup\{z_w\}\) gives
\[
 w_U[\alpha,z_w]|_{V(w_D)\cup\{z_w\}}=w_D[\alpha,z_w]
 \qquad\text{for every }U\in\binom Dr .
\]
For \(U\in\binom{A(w)}r\), if the set of \emph{missing labels}
\(\mathcal M_w(U)\) is empty, then the chosen edges cover \(w_U\).
\end{proposition}

\begin{proof}
Let \(E\) be the underlying \(k\)-set of \(w_D[\alpha,z_w]\). Its
unique new vertex \(z_w\) determines \(w\), and the omitted vertices
of \(\rho\) determine \(D=\{i\in I:x_i\notin E\}\). We choose at
most one label for this pair \((w,D)\).

For \(U\in\binom Dr\), we have \(\alpha\in L(w_D)\subseteq L(w_U)\).
Deleting the two vertices indexed by \(D\setminus U\) from
\(w_U[\alpha,z_w]\) leaves \(z_w\) immediately after \(\alpha\),
or first if \(\alpha=*\), proving the restriction formula.

Suppose \(\mathcal M_w(U)=\varnothing\) and let \(\sigma\) be any
order of all vertices containing \(w_U\). Its restriction to
\(V(w_U)\cup\{z_w\}\) is \(w_U[\alpha,z_w]\) for some
\(\alpha\in L(w_U)\). Since no label is missing, \(\alpha=\alpha_w(D)\)
for some \(D\supset U\). By the restriction formula, \(\sigma\)
contains \(w_D[\alpha,z_w]\).
\end{proof}

Let \(\mathcal W\) be the family of pairs \((w,U)\) such that \(w\)
interleaves \(\rho\) and \(\tau\) and \(U\in\binom{A(w)}r\).
Taking \(u=r\) in~\eqref{eq:pairs} gives
\(|\mathcal W|=\binom{\ell}{r}\binom mb=N\).
There are \((m+1)N\) gaps to cover. One edge covers a gap in each
of \(\binom{r+2}2\) orders, suggesting a bound of order \(mN/r^2\).
The difficulty is that we may choose only one label for \((w,D)\)
even when the orders \(w_U\) with \(U\in\binom Dr\) still need
different labels.

For \(U\in\binom Ar\) and \(T\in\binom{A\setminus U}2\), we can
separate the common labels \(P_w\) from the others as follows.
\[
 L(w_U)=P_w\mathbin{\dot\cup}\{x_i:i\in A\setminus U\},\qquad
 L(w_{U\cup T})=L(w_U)\setminus\{x_i:i\in T\}.
\]

Thus every pair \(T\) allows all common labels, whereas \(x_i\)
for \(i\in A\setminus U\) is available only if \(i\notin T\).
We treat the two types of labels separately.

Let \(M_s=(m+1)6^{-3s}\). At step \(s\) we aim to reduce the number
of common labels still needed from at most \(M_s\) to at most
\(M_{s+1}\). For \(S=\lfloor\log(m+1)/(3\log6)\rfloor\), we have
\(|P_w|\le M_0\) whenever \((w,U)\in\mathcal W\) and \(M_{S+1}<1\),
so it suffices to carry out steps \(0,\ldots,S\).

Let \(a_s=5/6^{s+1}\) as in Section~\ref{subsec:main}. Independently
for each \(i\in I\), assign \(i\) to one of the blocks \(B_0,\ldots,B_S\)
with probabilities \(a_0,\ldots,a_S\), respectively, or to no block
with the remaining probability. The blocks are common to all \(w\).
At step \(s\) we use only pairs \(T\subseteq B_s\). Then
\((U\cup T)\cap B_j=U\cap B_j\) for \(j<s\), so the choices on
earlier blocks can be made to agree for \(U\) and \(U\cup T\).

For \((w,U)\in\mathcal W\), let \(h_s=|(A(w)\setminus U)\cap B_s|\).
There are \(\binom{h_s}2\) available pairs at step \(s\). We need
a lower bound on this number in every block for all but a small
fraction of the pairs in \(\mathcal W\).

\Needspace{10\baselineskip}
\pdfbookmark[2]{Lemma 3.3}{bmblocks}
\begin{lemma}\label{lem:blocks}
Let \((w,U)\) be a pair chosen uniformly at random from
\(\mathcal W\), independently of the random blocks \(B_0,\ldots,B_S\).
Let \(h=|A(w)\setminus U|\) and \(t=|I\setminus U|=\lfloor n^{3/4}\rfloor\).
Then \(\E(h\mid U)=H\), where \(H=tb/m\), and for every fixed
\(0<\delta<1\),
\[
 \Prob\bigl(h_s<(1-\delta)a_sH\text{ for some }0\le s\le S\bigr)
 =o(m^{-3}).
\]
\end{lemma}

\begin{proof}
By Lemma~\ref{lem:restore}, conditional on \(U\), \(w_U\) is uniform
over the \(\binom mb\) interleavings of \(\rho-U\) and \(\tau\).
Counting the entries of \(\tau\) in each of the \(b+1\) gaps of
\(\rho-U\) gives a bijection with the nonnegative integer vectors
of length \(b+1\) and sum \(d\).

For \(i\in I\setminus U\), the vertices \(x_i\) and \(x_{i+1}\) are
consecutive in \(\rho-U\). Let \(Z_i\) indicate whether an entry of
\(\tau\) lies between them in \(w_U\). Restoring the deleted vertices
leaves this gap unchanged since \(i\notin U\). Hence
\(h=\sum_{i\in I\setminus U}(1-Z_i)\). For \(J\subseteq I\setminus U\)
with \(j=|J|\le d\), subtracting one from each of the \(j\) prescribed
positive coordinates gives
\[
 \Prob(Z_i=1\text{ for all }i\in J\mid U)
 =\frac{\binom{m-j}b}{\binom mb}
 =\prod_{a=0}^{j-1}\frac{d-a}{m-a}\le(d/m)^j .
\]
For \(j>d\) the probability is zero. Taking \(j=1\) gives
\(\E(h\mid U)=t(1-d/m)=H\). For \(0<y\le1\), expanding the product
and applying the same bound to each monomial gives
\[
 \E(y^h\mid U)
 =\E\left(\prod_{i\in I\setminus U}\bigl(y+(1-y)Z_i\bigr)
       \,\middle|\,U\right)
 \le \bigl(y+(1-y)d/m\bigr)^t .
\]
Given \((w,U)\), each of the \(h\) indices belongs to \(B_s\)
independently with probability \(a_s\), so \(h_s\) has conditional
distribution \(\operatorname{Bin}(h,a_s)\).
Taking \(y=1-a_s+a_se^{-\delta}\) gives
\[
 \E e^{-\delta h_s}=\E y^h
 \le\bigl(1-(1-e^{-\delta})a_sb/m\bigr)^t
 \le\exp\bigl(-(1-e^{-\delta})a_sH\bigr).
\]
By Markov's inequality and \(1-e^{-\delta}\ge\delta-\delta^2/2\),
\[
 \Prob\bigl(h_s<(1-\delta)a_sH\bigr)
 \le e^{\delta(1-\delta)a_sH}\E e^{-\delta h_s}
 \le\exp(-\delta^2a_sH/2).
\]
Since \(n=m^{1-o(1)}\) and \(b\sim n/2\), we have \(H=m^{3/4+o(1)}\).
Thus \(6^{-S}\ge(m+1)^{-1/3}\) gives \(a_sH\ge m^{5/12-o(1)}\)
for every \(s\le S\). Summing over \(O(\log m)\) blocks proves the lemma.
\end{proof}

Let \(c_s=3\log 6+2^s/20\) as in Section~\ref{subsec:main}.
Suppose that \(1\le g\le M_s\) common labels remain.
After \(L\) independent uniform draws from these \(g\) labels,
the probability of missing any fixed one is
\((1-1/g)^L\le e^{-L/M_s}\). Thus \(L\ge c_sM_s\) would leave
at most \(M_se^{-c_s}<6^{-3}M_s=M_{s+1}\) labels in expectation.

At step \(s\) we mark subsets of \(B_s\), using the same marks
for all \(w\) and \(U\). For fixed \((w,U)\) the \(\binom{h_s}2\)
pairs \(T\) in \((A\setminus U)\cap B_s\) give distinct subsets
\((U\cap B_s)\cup T\). For the marking probability we take
\[
 p_s=\frac{2c_sM_s}{(a_sH)^2},\qquad
 \text{so that }\quad p_s\binom{h_s}2\sim c_sM_s\quad\text{when }h_s\sim a_sH.
\]
Let \(p=\sum_{s=0}^S p_s\). By~\eqref{eq:sum},
\(p<19(m+1)/H^2=o(1)\).

For \(i\in A\setminus U\), at least \(\binom{h_0-1}2\) pairs in
the first block avoid \(i\). Under the bound on \(h_0\) in
Lemma~\ref{lem:blocks} this is \(\Omega(H^2)\). For the \(h\le t\)
labels outside \(P_w\) we use \(q=t(\log m)^2/H^2=o(m/H^2)\).

Lemma~\ref{lem:local} allows us to discard a fraction \(o(1)\) of
the deletion sets \(U\). For the remaining \(U\), we shall use
Lemma~\ref{lem:replace} to cover each order with a missing label
at a cost of \(\Theta(m)\) edges. We therefore need bounds both on
the probability of choosing an edge and on the proportion of orders
left to cover.

\Needspace{11\baselineskip}
\pdfbookmark[2]{Lemma 3.4}{bmmarks}
\begin{lemma}\label{lem:marks}
There is a random choice of a family \(\G\subseteq\binom Ir\) and
labels \(\alpha_w(D)\) as in Proposition~\ref{prop:labels} such that
\begin{enumerate}
\renewcommand{\labelenumi}{\textup{(\roman{enumi})}}
\item \(\Prob(U\notin\G)\le p\) for each \(U\in\binom Ir\),
\item \(\Prob(\alpha_w(D)\ne\bot)\le p+q\) for each \(w,D\),
\item \(\Prob(U\in\G,\,\mathcal M_w(U)\ne\varnothing)=o(m^{-3})\)
for a pair \((w,U)\) chosen uniformly at random from \(\mathcal W\),
independently of the construction.
\end{enumerate}
\end{lemma}

\begin{proof}
Choose the blocks \(B_0,\ldots,B_S\) as in Lemma~\ref{lem:blocks}.
Given the blocks, mark each \(Q\subseteq B_s\) with probability
\(p_s\), independently for all pairs \((s,Q)\).
For \(R\subseteq I\), let \(J(R)=\{s:R\cap B_s\text{ is marked}\}\).
Let \(\G=\{U\in\binom Ir:J(U)=\varnothing\}\).
The union bound gives
\(\Prob(J(R)\ne\varnothing)\le\sum_{s=0}^S p_s=p\).
Taking \(R=U\) proves (i).
For \(U\in\G\) and \(D=U\cup T\) with \(T\subseteq B_s\), we can
recover \(s\) from \(D\) whenever \(D\cap B_s\) is marked.
Indeed, \(D\cap B_i=U\cap B_i\) is unmarked for every \(i\ne s\).

Several deletion sets can give rise to the same marked subset \(Q\)
but have different common labels remaining. For each triple \((w,s,Q)\)
with \(Q\subseteq B_s\) marked, choose a uniform random order of \(P_w\),
independently for distinct triples.

Fix \(w\). For each marked \(Q\subseteq B_s\), we use the same order
for every \(F\subseteq P_w\). Thus \(f_s(Q,F)\) selects the first
member of \(F\) in this order when \(F\ne\varnothing\).
If \(Q\) is unmarked or \(F=\varnothing\), let \(f_s(Q,F)=\bot\).

For each \(R\subseteq A\), we determine the remaining common labels
\(F_s(R)\) recursively. This will allow us to choose a label for
\((w,D)\) from \(F_s(D)\) without specifying \(U\).
\Needspace{5\baselineskip}
Let \(F_0(R)=P_w\). For each available pair \(T\in\mathcal T_s(R)\)
with \((R\cap B_s)\cup T\) marked, delete the first remaining label
in the corresponding order, if any. All deletions are simultaneous, so
\[
 F_{s+1}(R)=F_s(R)\setminus
 \bigl\{f_s\bigl((R\cap B_s)\cup T,F_s(R)\bigr):T\in\mathcal T_s(R)\bigr\}.
\]

For \(D\in\binom A{r+2}\), make a separate random choice \(\xi_w(D)\)
for labels outside \(P_w\). If \(D=A\), let \(\xi_w(D)=\bot\).
Otherwise, with probability \(q\) choose \(\xi_w(D)\) uniformly
at random from \(\{x_i:i\in A\setminus D\}\), and with probability
\(1-q\) let \(\xi_w(D)=\bot\). Make these choices independently
for distinct \((w,D)\) and independently of all previous choices. Let
\[
 \alpha_w(D)=
 \begin{cases}
 f_s(D\cap B_s,F_s(D)) & \text{if } J(D)=\{s\},\\
 \xi_w(D)              & \text{if } J(D)=\varnothing,\\
 \bot                  & \text{if } |J(D)|\ge2 .
 \end{cases}
\]
Then \(\alpha_w(D)\in L(w_D)\cup\{\bot\}\) and
\(\Prob(\alpha_w(D)\ne\bot)\le
\Prob(J(D)\ne\varnothing)+\Prob(\xi_w(D)\ne\bot)\le p+q\),
proving (ii).

\Needspace{11\baselineskip}
For (iii), fix \((w,U)\in\mathcal W\) and write \(A=A(w)\).
We first check that every label deleted from \(F_s(U)\) is supplied
by an edge whenever \(U\in\G\).

\begin{claim}\label{cl:assigned}
If \(U\in\G\), then
\[
 F_s(U)\setminus F_{s+1}(U)\subseteq
 \{\alpha_w(U\cup T):T\in\mathcal T_s(U)\}
 \qquad(0\le s\le S).
\]
In particular, \(\mathcal M_w(U)\cap P_w\subseteq F_{S+1}(U)\).
\end{claim}

\begin{proof}
\renewcommand{\qedsymbol}{\ensuremath{\diamond}}
Let \(\alpha\in F_s(U)\setminus F_{s+1}(U)\). For some
\(T\in\mathcal T_s(U)\), the set \(Q=(U\cap B_s)\cup T\) is marked
and \(\alpha=f_s(Q,F_s(U))\). Let \(D=U\cup T\). Then \(D\cap B_s=Q\),
whereas \(D\cap B_i=U\cap B_i\) is unmarked for \(i\ne s\) since
\(U\in\G\). Thus \(J(D)=\{s\}\). Since \((A\setminus R)\cap B_i=(A\cap B_i)\setminus(R\cap B_i)\),
the recursion for \(F_s(R)\) depends on \(R\) only through
\(R\cap B_i\) for \(i<s\). Thus \(F_s(D)=F_s(U)\), giving
\[
 \alpha_w(D)=f_s(D\cap B_s,F_s(D))=f_s(Q,F_s(U))=\alpha .
\]
Since \(F_0(U)=P_w\), a label in \(P_w\) assigned to no \(D\supset U\)
must remain in \(F_{S+1}(U)\).
\end{proof}

Suppose that \(U\in\G\) and some common label is missing.
By Claim~\ref{cl:assigned}, \(F_{S+1}(U)\ne\varnothing\).
Since \(M_{S+1}<1\), there is a first step \(s\) at which
\(|F_{s+1}(U)|>M_{s+1}\). We estimate the probability of this event
under the lower bounds on \(h_s\) in Lemma~\ref{lem:blocks}.

Let \(\lambda=3\log 6\) and \(\eta_s=2^s/40\), so that
\(c_s=\lambda+2\eta_s\) and \(M_{s+1}=e^{-\lambda}M_s\).
Choose \(0<\delta<1\) so small that
\[
 (1-\delta)^2>\frac{\lambda+\eta_0}{\lambda+2\eta_0}
 \ge\frac{\lambda+\eta_s}{\lambda+2\eta_s}\qquad(s\ge0),
\]
where the second inequality holds since
\((\lambda+u)/(\lambda+2u)\) decreases in \(u>0\).

For the next two claims, fix blocks \(\mathcal B=(B_0,\ldots,B_S)\)
with \(h_s\ge(1-\delta)a_sH\) for all \(s\le S\).
Write \(\Prob_*=\Prob(\,\cdot\mid w,U,\mathcal B,U\in\G)\).
Under \(\Prob_*\), each \(U\cap B_s\) is unmarked and the other marks
remain independent with their original probabilities.

\Needspace{7\baselineskip}
\begin{claim}\label{cl:common}
\(\Prob_*(\mathcal M_w(U)\cap P_w\ne\varnothing)=o(m^{-3})\).
\end{claim}

\begin{proof}
\renewcommand{\qedsymbol}{\ensuremath{\diamond}}
Since \(\min_{s\le S} a_sH\to\infty\) and
\(p_s=2(\lambda+2\eta_s)M_s/(a_sH)^2\), for large \(m\) and all \(s\le S\),
\[
 \frac{h_s(h_s-1)}{(a_sH)^2}
 \ge (1-\delta)^2-\frac{1-\delta}{a_sH}
 \ge\frac{\lambda+\eta_s}{\lambda+2\eta_s},
 \qquad p_s\binom{h_s}2\ge(\lambda+\eta_s)M_s .
\]

Under \(\Prob_*\), condition further on the marks and orders in all
blocks preceding \(B_s\). Denote the resulting probability and
expectation by \(\Prob_s\) and \(\E_s\). This fixes \(F_s(U)\).
Let \(g=|F_s(U)|\) and \(Y=|F_{s+1}(U)|\). Since \(|F_0(U)|\le M_0\)
and \(g=0\) implies \(Y=0\), the first step with \(Y>M_{s+1}\)
must have \(1\le g\le M_s\). Assume this bound on \(g\).

The \(\binom{h_s}2\) pairs \(T\in\mathcal T_s(U)\) give distinct subsets
\((U\cap B_s)\cup T\), all different from \(U\cap B_s\).
Each is marked with probability \(p_s\). If marked, its random
order selects each label in \(F_s(U)\) with probability \(1/g\).
By independence across pairs, for \(K\in\binom{F_s(U)}j\),
\[
 \Prob_s(K\subseteq F_{s+1}(U))
 =\left(1-\frac{p_sj}{g}\right)^{\binom{h_s}2}
 \le\exp\left(-\frac{p_sj}{g}\binom{h_s}2\right)
 \le e^{-j(\lambda+\eta_s)} .
\]
Summing over \(K\) gives \(\E_s\binom Yj\le\binom gj e^{-j(\lambda+\eta_s)}\).
By the binomial theorem and \(ge^{-\lambda}\le M_{s+1}\),
\[
 \begin{aligned}
 \E_s e^{\eta_sY}
 &=\sum_{j=0}^g(e^{\eta_s}-1)^j\E_s\binom Yj\\
 &\le\bigl(1+(e^{\eta_s}-1)e^{-(\lambda+\eta_s)}\bigr)^g
 \le\exp\bigl((1-e^{-\eta_s})M_{s+1}\bigr).
 \end{aligned}
\]
Markov's inequality gives
\[
 \Prob_s(Y>M_{s+1})
 \le\exp\bigl(-(\eta_s-1+e^{-\eta_s})M_{s+1}\bigr).
\]
\Needspace{12\baselineskip}
For \(u\ge1/40\), \((u-1+e^{-u})/u=\int_0^1(1-e^{-ux})\,dx\)
is bounded below by its positive value at \(1/40\).
Since \(2^sM_{s+1}\) decreases with \(s\), the definition of \(S\) gives
\[
 2^s M_{s+1}\ge 2^S M_{S+1}\ge 6^{-3}2^S,\qquad
 2^S\ge\tfrac12(m+1)^{(\log 2)/(3\log 6)} .
\]
Thus \(\Prob_s(Y>M_{s+1})\le\exp(-\Omega(2^S))\) whenever \(g\le M_s\).
Summing over the first step at which \(|F_{s+1}(U)|>M_{s+1}\)
and applying Claim~\ref{cl:assigned}, we obtain
\[
 \Prob_*(\mathcal M_w(U)\cap P_w\ne\varnothing)
 \le \Prob_*(F_{S+1}(U)\ne\varnothing)
 \le(S+1)\exp(-\Omega(2^S))=o(m^{-3}).\qedhere
\]
\end{proof}

\Needspace{8\baselineskip}
For labels outside \(P_w\), it suffices to consider pairs \(T\)
in the first block \(B_0\).

\begin{claim}\label{cl:other}
\(\Prob_*(\mathcal M_w(U)\setminus P_w\ne\varnothing)=o(m^{-3})\).
\end{claim}

\begin{proof}
\renewcommand{\qedsymbol}{\ensuremath{\diamond}}
Fix \(i\in A\setminus U\) and let \(D=U\cup T\) for a pair \(T\)
in \((A\setminus U)\cap B_0\) avoiding \(i\). Since \(U\in\G\),
all \(D\cap B_s=U\cap B_s\) with \(s>0\) are unmarked. As
\(D\cap B_0\ne U\cap B_0\), it is marked with probability \(p_0\).
In that case \(\alpha_w(D)\in P_w\cup\{\bot\}\).
Otherwise \(\alpha_w(D)=\xi_w(D)\), which selects \(x_i\) with
probability \(q/(h-2)\) since \(i\in A\setminus D\) and
\(|A\setminus D|=h-2\). Hence
\[
              \Prob_*(\alpha_w(D)=x_i)=\frac{(1-p_0)q}{h-2}.
\]
Distinct pairs \(T\) give distinct intersections \(D\cap B_0\), so both
the marks and the choices \(\xi_w(D)\) are independent across these
pairs. There are at least \(\binom{h_0-1}2\) such pairs. Thus
\[
 \begin{aligned}
 \Prob_*(x_i\in\mathcal M_w(U))
 &\le\left(1-\frac{(1-p_0)q}{h-2}\right)^{\binom{h_0-1}2}\\
 &\le\exp\left(-\binom{h_0-1}2\frac{(1-p_0)q}{t}\right)
 =\exp\bigl(-\Omega((\log m)^2)\bigr),
 \end{aligned}
\]
where \(t\ge h\ge h_0\ge(1-\delta)a_0H\), \(p_0=O(m/H^2)=o(1)\)
and \(q/t=(\log m)^2/H^2\). Summing over the \(h\le m\) labels
proves the claim.
\end{proof}

Claims~\ref{cl:common} and~\ref{cl:other} hold uniformly for all pairs
and blocks satisfying the lower bounds on \(h_s\). Averaging over
\((w,U)\) and the blocks and using Lemma~\ref{lem:blocks}, we obtain
\[
 \Prob(U\in\G,\,\mathcal M_w(U)\ne\varnothing)
 \le\Prob\bigl(\exists s\le S:h_s<(1-\delta)a_sH\bigr)+o(m^{-3})
 =o(m^{-3}).\qedhere
\]
\end{proof}

\Needspace{10\baselineskip}
\pdfbookmark[2]{Completing the proof of Lemma 2.3}{bmfinish}
\begin{proof}[Proof of Lemma~\ref{lem:local}]
Choose \(\G\) and the labels \(\alpha_w(D)\) as in Lemma~\ref{lem:marks}.
By Lemma~\ref{lem:restore}, we must cover \(w_U\) for all
\((w,U)\in\mathcal W\) with \(U\in\G\). Include the edge
\(w_D[\alpha_w(D),z_w]\) for each \((w,D)\) with \(\alpha_w(D)\ne\bot\).
By Proposition~\ref{prop:labels}, it remains to cover the orders
corresponding to the pairs in
\(\mathcal R=\{(w,U)\in\mathcal W:U\in\G,\ \mathcal M_w(U)\ne\varnothing\}\).
For each \((w,U)\in\mathcal R\), cover \(w_U\) by applying Lemma~\ref{lem:replace} to its first \(k\) entries with a fresh
vertex \(z_{w,U}\). All underlying \(k\)-sets are distinct, and each
contains exactly one vertex outside \(V(\rho)\cup V(\tau)\).

For a uniform pair \((w,U)\) from \(\mathcal W\), independent of
the construction, Lemma~\ref{lem:marks}(iii) gives
\[
        \E|\mathcal R|=N\Prob((w,U)\in\mathcal R)=N\cdot o(m^{-3}).
\]
The expected number of additional edges is
\((\lfloor k/2\rfloor+1)\E|\mathcal R|=o(N/m^2)\).

\Needspace{15\baselineskip}
Taking \(u=r+2\) in~\eqref{eq:pairs} and using \(\ell-r=t\), we obtain
\[
 \frac1N\sum_w\binom{|A(w)|}{r+2}
 =\frac{\binom{\ell}{r+2}\binom{m-2}{b-2}}
         {\binom{\ell}{r}\binom mb}
 =\frac{t(t-1)b(b-1)}{(r+1)(r+2)m(m-1)}
 \le\frac{H^2}{r^2}.
\]
The last inequality uses \((b-1)/(m-1)\le b/m\).
By Lemma~\ref{lem:marks}(ii), each pair \((w,D)\) contributes an edge
with probability at most \(p+q\). Since
\[
 pH^2=(m+1)\sum_{s=0}^S\frac{2c_s}{6^{3s}a_s^2},\qquad
 qH^2=t(\log m)^2=o(m),
\]
the total number \(C\) of edges satisfies
\[
 \E C\le(p+q)\frac{H^2N}{r^2}+o(N/m^2)
 \le\left(\sum_{s\ge0}\frac{2c_s}{6^{3s}a_s^2}+o(1)\right)
            \frac{mN}{r^2}.
\]

\Needspace{12\baselineskip}
It remains to obtain the bounds on \(|\G|\) and \(C\) simultaneously.
Lemma~\ref{lem:marks}(i) gives \(\E(\binom{\ell}{r}-|\G|)\le p\binom{\ell}{r}\).
By Markov's inequality, the event
\[
             E=\left\{|\G|\ge(1-\sqrt p)\binom{\ell}{r}\right\}
\]
has probability at least \(1-\sqrt p\). Since \(C\ge0\) and \(p=o(1)\),
the strict bound in~\eqref{eq:sum} yields
\[
 \E(C\mid E)\le\frac{\E C}{\Prob(E)}
       \le\frac{\E C}{1-\sqrt p}<19\,\frac{mN}{r^2}
\]
for all sufficiently large \(m\). Choose an outcome in \(E\) with
\(C\le19mN/r^2\). Relabeling the vertices by their positions in
\(\rho\) and \(\tau\) gives a cover with the same family \(\G\)
for every pair of permutations of the prescribed lengths.
\end{proof}

\bigskip
{\small\noindent\textbf{Declaration of AI use.}\enspace
The author had long considered a semi-random approach to both Property~O
and Property~B based on successive random partial covers.
ChatGPT (GPT-6.3~Astra) was used over the past several months to test
this idea, help develop the construction and proof, and assist with writing.
The author takes full responsibility for the mathematics and its presentation.\par}

\Needspace{18\baselineskip}
\phantomsection

\end{document}